\documentclass{amsart}
\usepackage{epsfig}
\usepackage{amsmath}
\usepackage{amssymb}
\usepackage{amscd}
\usepackage{graphicx}
\usepackage{xcolor}
\usepackage{float}
\usepackage{verbatim}
\usepackage{bbm}
\usepackage{cancel}
\usepackage{enumerate}
\usepackage{hyperref}

\newtheorem{thm}{Theorem}[section]
\newtheorem{lem}[thm]{Lemma}

\newtheorem{cor}[thm]{Corollary}
\newtheorem{defn}[thm]{Definition}

\theoremstyle{remark}

\def \N {\mathbb N}

\def \F {\mathcal F}

\def \M {\mathcal M}

\def \eps {\varepsilon}

\def \sq {sequence}

\def \tl {topological}
\def \im {invariant measure}
\def \inv {invariant}

\def \ds {dynamical system}

\def \diam {\mathsf{diam}}

\def \pr1 {\hspace{1pt}+\hspace{-5pt}^\rightarrow\hspace{3pt}}
\def \pl1 {\hspace{3pt}^\leftarrow\hspace{-5pt}+\hspace{1pt}}
\def \pl{\looparrowleft}
\def \pr{\looparrowright}

\numberwithin{equation}{section}

\begin{document}

\title{Lifting generic points II}

\author{Tomasz Downarowicz}

\address{\vskip 2pt \hskip -12pt Tomasz Downarowicz (corresponding author)}

\address{\hskip -12pt Faculty of Pure and Applied Mathematics, Wroc\l aw University of Science and Technology, Wroc\l aw, Poland}

\email{downar@pwr.edu.pl}

\thanks{The research is supported by NCN (National Science Foundation, Poland), Grant no. 2022/47/B/ST1/02866.}

\begin{abstract}
We generalize \cite[Theorem~1.3]{DW} which asserts that, given a point $y\in Y$, quasi-generic for an \im\ $\nu$ supported by a \tl\ \ds\ $(Y,S)$, and a joining $\xi$ of an ergodic measure $\mu$ on $X$ with $\nu$, where $(X,T)$ is a \tl\ \ds\ with the weak specification property, there exists a point $x\in X$ generic for $\mu$ and such that the pair $(x,y)$ is quasi-generic for $\xi$. The generalization replaces ``quasi-generic'' and ``generic'' by ``$\F$-quasi-generic'' and ``$\F$-generic'', respectively, where $\F$ is an arbitrary F\o lner \sq\ in $\N_0$.  
\end{abstract}

\maketitle

\section{Introduction and basic notions}
To our knowledge, the first theorem about lifting a point $y\in\Lambda_2^{\N_0}$, generic for a measure $\nu$, to a pair $(x,y)\in \Lambda_1^{\N_0}\times\Lambda_2^{\N_0}$ ($\N_0=\N\cup\{0\}$, $\Lambda_1$ and $\Lambda_2$ are finite alphabets), generic for a joining $\mu\vee\nu$, was proved by T.\ Kamae in 1973 \cite{K1}. Three years later, the result was reinforced by the same author in \cite{K2}, where it was shown that the point $x$ can be found within a system $X$ (not necessarily the full shift) as long as $X$ has the so-called vague specification property and $\mu$ is ergodic and supported by $X$. A similar result appears as \cite[Theorem~1.3]{DW}: here $\mu$ is also assumed to be ergodic, and $X$ has a different specification property, by some authors called \emph{almost weak}, by others just \emph{weak}. Recently, M.E.\ Can and A.\ Trilles in \cite{CT} proved that the vague specification property is actually weaker than the weak specification property, and hence the result in~\cite{K2} is stronger than that in \cite{DW}. Nevertheless, the weak specification property remains useful as it is, on the one hand, satisfied by automorphisms of compact Abelian groups (see~\cite{Da}) and, on the other hand, is more manageable in certain proofs. We will focus on the result of~\cite{DW} because it admits a generalization that, at the moment, seems inaccessible when the weaker vague specification is assumed. So, at the base of this work lies the following theorem (by a \emph{\tl\ \ds} $(X,T)$ we mean a compact metric space $X$ and a continuous transformation $T:X\to X$, by a \emph{measure} we always mean a Borel probability measure):

\begin{thm}\label{ntdw}{\rm (\cite[Theorem~1.3]{DW})}
Let $(X,T)$ and $(Y,S)$ be \tl\ \ds s, and let $\xi$ be an invariant measure on the product system $(X\times Y,T\times S)$, with marginals $\mu$ and $\nu$ on $X$ and $Y$, respectively. Assume that the system $(X,T)$ has the weak specification property and that $\mu$ is ergodic. Suppose also that $y\in Y$ is quasi-generic for the measure $\nu$. Then there exists a point $x\in X$, generic for $\mu$, and such that the pair $(x,y)$ is quasi-generic for $\xi$.
\end{thm}

This paper is devoted to strengthening the above theorem by showing that it remains valid when the notions ``generic'' and ``quasi-generic'' are understood with respect to an arbitrary F\o lner \sq\ in $\N_0$. 

\begin{defn}\label{folner}
A \sq\ $\F=(F_n)_{n\ge1}$ of nonempty finite subsets of $\N_0$ is called a \emph{F\o lner \sq\ in $\N_0$} if
\begin{equation}\label{pr}
\lim_{n\to\infty}\frac{F_n\cap(F_n+1)}{F_n}=1.
\end{equation}
\end{defn}
Clearly, any sub\sq\ of a F\o lner \sq\ is again a F\o lner \sq.
\begin{defn}\label{gener}Let $\F=(F_m)_{m\ge1}$ be a F\o lner \sq\ in $\N_0$.
A point $x$ in a \tl\ \ds\ $(X,T)$ is \emph{$\F$-generic} for a measure $\mu$ on $X$ if 
$$
\lim_{m\to\infty}\frac1{|F_m|}\sum_{n\in F_m}\delta_{T^n(x)}=\mu
$$
in the weak* topology.
\end{defn}
The F\o lner property \eqref{pr} implies that if $\mu$ admits $\F$-generic points, then $\mu$ is necessarily \inv. A point is \emph{$\F$-quasi-generic} for $\mu$ if it is $\F'$-generic for $\mu$, where $\F'$ is a sub\sq\ of $F$.
\smallskip

The main theorem of this paper reads: 

\begin{thm}\label{ntdw1}
Let $(X,T)$ and $(Y,S)$ be \tl\ \ds s, and let $\xi$ be an invariant measure on the product system $(X\times Y,T\times S)$, with marginals $\mu$ and $\nu$ on $X$ and $Y$, respectively. Assume that the system $(X,T)$ has the weak specification property and that $\mu$ is ergodic. Suppose also that $y\in Y$ is $\F$-quasi-generic for the measure $\nu$, where $\F$ is a F\o lner \sq\ in $\N_0$. Then there exists a point $x\in X$, $\F$-generic for $\mu$, and such that the pair $(x,y)$ is $\F$-quasi-generic for $\xi$.
\end{thm}

The difficulty in proving the above generalization arises from the fact that an arbitrary F\o lner \sq\ $\F=(F_n)_{n\ge1}$ in $\N_0$ may behave quite strangely. For example, the sets $F_n$ may be disjoint and distributed very sparsely along $\N_0$ (their union may be a set of density zero), on the other hand, they may admit large intersections without being contained in one another. Each of the sets may consist of separated intervals of various lengths and even single points.
We need to control the behavior of the orbits of $x$ and $y$ within the sets $F_n$ for all configurations that are possible within a F\o lner \sq\ $\F$. The situation may be slightly improved by employing an equivalence relation between F\o lner \sq s and a lemma cited below.
\begin{defn}\label{foleq}
Two F\o lner \sq s $\F=(F_n)_{n\ge1}$ and $\mathcal G=(G_n)_{n\ge1}$ in $\N_0$ are \emph{equivalent} if $\lim_{n\to\infty}\frac{|F_n\triangle G_n|}{|F_n\cup G_n|}=0$. 
\end{defn}
Note that if $\F$ and $\mathcal G$ are equivalent then a point $x$ is $\F$-generic for a measure $\mu$ if and only if $x$ is $\mathcal G$-generic for $\mu$.

\begin{lem}\label{foint}{\rm(\cite[Lemma~8.2]{BDM})}
Let $\F=(F_n)_{n\ge1}$ be an arbitrary F\o lner \sq\ in $\N_0$. There exists a
\sq\ of natural numbers $(\ell_n)_{n\ge1}$ tending to infinity and a F\o lner
\sq\ $\mathcal G=(G_n)_{n\ge1}$ equivalent to $\F$, such that for each $n$, the set  $G_n$ is a disjoint union of intervals, each of length at least~$\ell_n$.
\end{lem}

Further modifications of $\F$ will be made in the proof of the main theorem.

\section{Preliminaries and technical lemmas}
For a survey on several variants of shadowing and the specification property, we refer the reader to~\cite{KLO}. In this paper we use only one notion, the weak specification property (Dateyama in \cite{Da} calls it \emph{the almost weak specification property}). The definitions below are equivalent to those in~\cite{KLO}; however, we have slightly modified the terminology to make it better suited to our purposes. 

\smallskip\noindent{\bf Notation}: We abbreviate $[m,n]\cap\N_0,\ [m,n)\cap\N_0,\ (m,n]\cap\N_0$ and $(m,n)\cap\N_0$ by $[m,n],\ [m,n),\ (m,n]$ and $(m,n)$, respectively. 

\begin{defn}\label{specif}
Consider a topological dynamical system  $(X,T)$. 
\begin{enumerate}
    \item By a \emph{specification} we will mean any function $s:D\to X$, where $D$ is a nonempty subset of $\N_0$. 
    \item The domain $D$ is the union of finitely or countably many pairwise disjoint finite intervals $[a_i,b_i)$ ($i\in[1,\infty)$ or $i\in[1,I]$ for some $I\ge1$) satisfying 
    $$
    s(n)=T(s(n-1))
    $$ 
    for every $n\in (a_i,b_i)$. The restriction $s|_{[a_i,b_i)}$ is called an \emph{orbit segment} (note that an orbit segment can be a single point). Any specification splits into orbit segments: 
    $$
    s=s|_{[a_1,b_1)}\cup s|_{[a_2,b_2)}\cup s|_{[a_3,b_3)}\cup\dots\ .
    $$
    \item Maximal intervals contained in the complement of $D$ are called \emph{gaps}.
    \item A specification is \emph{gapless} if its domain is $\N_0$. The orbit segments then have the form $s|_{[0,a_2)},\ s|_{[a_2,a_3)},\ s|_{[a_3,a_4)}\dots$ .
    \item A gapless specification is called a \emph{quasi-orbit} if it consists of orbit segments whose lengths tend to infinity.\footnote{In \cite{KL} quasi-orbits are defined by a slightly weaker condition: the lengths of the orbit segments tend to infinity \emph{on average}. However, the averaging is with respect to the standard F\o lner \sq\ in $\N_0$, which makes that notion not well suited for our setup.}
    \item If $s:D\to X$ is a specification defined on an infinite domain $D$ represented as an increasing \sq\ of integers $D=\{d_0,d_1,d_2,d_3,\dots\}$, then by \emph{removing the gaps of $s$} we will understand the creation of a gapless specification $\tilde s$ defined by the formula $\tilde s(n)=s(d_n)$ ($n\ge0$). In this process, each orbit segment of $s$ is transformed into an orbit segment of $\tilde s$ of the same length.
\end{enumerate}
\end{defn}

An important example of a gapless specification is the orbit of a point $x\in X$: 
$$
s_x = \{x,T(x),T^2(x),\dots\}.
$$
The division into orbit segments $s_x|_{[a_i,a_{i+1})}$ can be done by choosing any increasing \sq\ $(a_i)_{i\ge1}$ starting with $a_1=0$.

\begin{defn}\label{aws}
A \tl\ \ds\ $(X,T)$ has the \emph{weak specification property} if, for every $\eps>0$, there exists a function $M_\eps\colon\N\to\N$
such that 
\begin{equation}\label{toze}
\lim_{l\to\infty}\frac{M_\eps(l)}l=0,
\end{equation}
and the following condition holds: Let $s:D\to X$ be a specification with finitely many orbit segments:
$$
s=s|_{[a_1,b_1)}\cup s|_{[a_2,b_2)}\cup s|_{[a_3,b_3)}\cup\cdots\cup s|_{[a_I,a_{I+1})}.
$$
Assume that  
\begin{equation}\label{zal}
a_i-b_{i-1}\geq M_\eps(b_i-a_i),
\end{equation}
for each $i\in[2,I]$. Then there exists a point $x\in X$ satisfying 
\begin{equation}\label{tez}
d(T^n(x),s(n))\le\eps,
\end{equation}
for every $n\in D$.
\end{defn}

\begin{lem}\label{modme}
If $(X,T)$ has the weak specification property with some family of functions $M_\eps:\N\to\N$ ($\eps>0$), then it has the specification property with functions $M'_\eps:\N\to\N$ which are nondecreasing on $\N$.
\end{lem}

\begin{proof}
The functions $M'_\eps$ are defined as follows:
$$
M'_\eps(l) = \max_{l'\in[1,l]} M_{\eps'}(l') \ \ (\eps>0,\ l\ge1).
$$
It is immediate to see that these functions are nondecreasing and satisfy the requirements of Definition~\ref{aws}.
\end{proof}
From now on, whenever we assume that a \tl\ \ds\ has the weak specification property, by $M_\eps$ we will understand the nondecreasing functions denoted in Lemma~\ref{modme} as $M'_\eps$.

\begin{lem}\label{fulspec}
Suppose $(X,T)$ has the weak specification property. Let $s$ be a quasi-orbit with orbit segments $s|_{[a_i,a_{i+1})}$ ($i\ge1$, $a_1=0$). 
Then there exists a point $x\in X$ and a \sq\ $(\delta_i)_{i\ge1}$ converging to zero, such that:
$$
d(T^n(x),s(n))<\delta_i,
$$
for each $i\ge1$ and $n\in A_i$, where the sets $A_i=[b_i,a_{i+1})\subset[a_i,a_{i+1})$ satisfy
$$
\lim_{i\to\infty}\frac{|A_i|}{a_{i+1}-a_i}=1.
$$
\end{lem}

\begin{proof} 
By \eqref{toze}, for each $k\ge1$ there exists a positive integer $L_k$ such that for all $l\ge L_k$ we have
\begin{equation}\label{mon}
M_{2^{-k}}(l)\le2^{-k}l.
\end{equation}
Since the lengths of the orbit segments of $s$, $l_i=a_{i+1}-a_i$ tend to infinity, for each $k\ge1$ we can find $i_k$ such that $l_i\ge L_k$ for all $i\ge i_k$. We let $i_0=1$ and we choose the numbers $i_k$ to be strictly increasing in $k$. We divide the orbit segments of $s$ into ``clusters'' enumerated by $k\ge0$:
$$
c_k = \bigcup_{i=i_k}^{i_{k+1}-1} s|_{[a_i,a_{i+1})}.
$$

The cluster $c_0$ will be treated differently than the remaining ones. For each $i\in[i_0,i_1-1)$ we let $A_i$ be equal to the entire interval $[a_i,a_{i+1})$, while for each $k\ge1$, and each $i\in[i_k,i_{k+1})$ we define $A_i=[b_i,a_{i+1})$, where $b_i\in(a_i,a_{i+1})$ satisfies
\begin{equation}\label{eq}
b_i-a_i= \lceil2^{-k}(a_{i+1}-a_i)\rceil.
\end{equation}
Note that if we denote $l=a_{i+1}-a_i$, then, by \eqref{eq}, \eqref{mon}, and the monotonicity of the function $M_{2^{-k}}$, we get
$$
b_i-a_i\ge2^{-k}l\ge M_{2^{-k}}(l)\ge M_{2^{-k}}(|A_i|).
$$

We define a new specification $s'$ as the restiction $s|_D$, where $D=\bigcup_{i=1}^\infty A_i$. This specification has orbit segments
$$
s'|_{A_i}=s|_{A_i} \ \ (i\ge1).
$$
For $k\ge 0$ the \emph{domain of the $k$th cluster} of $s'$ is
$$
D_k=\bigcup_{i=i_k}^{i_{k+1}-1} A_i,
$$
in particular, $D_0=[0,a_{i_1})$. 
Let us summarize the properties of $s'$: It consists of orbit segments grouped in clusters. In the cluster $c_0$ there are no gaps between the orbit segments ($s'|_{D_0}=s|_{[0,a_{i_1})}$). In other clusters, the orbit segments have lengths $|A_i|=a_{i+1}-b_i$. Each orbit segment is preceded by a gap of length $b_i-a_i$. If the orbit segment belongs to the cluster $c_k$ with $k\ge1$, then 
\begin{equation}\label{maines}
b_i-a_i\ge M_{2^{-k}}(|A_i|).
\end{equation}
 \smallskip

We are now ready to construct, by induction, a \sq\ of points $x_K\in X$ ($K\ge1$) and to define the desired point $x$ as its limit.

\smallskip\noindent{\bf First step} (for $K=0$). We let $x_0$ be an arbitrary point in $X$. Without loss of generality, we assume that $\diam(X)=1$. Then $x_0$ satisfies
$$
d(T^n(x_0),s(n))\le\frac1{2^0},
$$
for each $n\in D_0$.

\smallskip\noindent{\bf Inductive step} (for $K>0$).
Suppose, we have defined a point $x_{K-1}$ so that 
$$
d(T^n(x_{K-1}),s(n))\le\frac1{2^k}+\frac1{2^{k+1}}+\dots+\frac1{2^{K-1}},
$$
for each $k\in[0,K)$ and $n\in D_k$.

Consider the finite specification $s_K$ composed of the orbit segment 
$$
s_{x_{K-1}}|_{[0,a_{i_K})}=\{T^n(x_{K-1}):n\in[0,a_{i_K})\}
$$ 
and all orbit segments of $s'$ belonging to the cluster $c_K$, i.e., $s'|_{A_i}$ with $i\in{[i_K,i_{K+1})}$. Note that for each orbit segment $s'|_{A_i}$ of $s_K$ (other than the first one), the preceding gap has length $b_i-a_i\ge M_{2^{-k}}(|A_i|)$. By the weak specification property, there exists an element $x_K\in X$ such that
$$
d(T^n(x_K),s_K(n))\le \frac1{2^k},
$$
for all $n\in[0,a_{i_K})\cup D_K$.
As a consequence, $x|_K$ satisfies
$$
d(T^n(x_K),s(n))\le\frac1{2^k}+\frac1{2^{k+1}}+\dots+\frac1{2^{K-1}}+\frac1{2^K},
$$
for each $k\in[0,K+1)$ and $n\in D_k$. 
This ends the induction.
\smallskip

Note that $d(x_K,x_{K-1})=d(x_K,s_K(0))\le 2^{-k}$, so, by the summability of the \sq\ $(2^{-k})_{k\ge1}$, the \sq\ $(x_K)_{K\ge1}$ converges to some $x\in X$. It remains to verify that $x$ fulfills the claims of the lemma.

For each $i\ge1$ we let $k_i$ be such that $A_i\subset c_{k_i}$, i.e., $k_i$ is a unique $k$ such that $i\in[i_k,i_{k+1})$. Clearly, $k_i$ depends non-decreasingly on $i$. Let us define $\delta_i=\frac1{2^{k_i-1}}$ and note that the \sq\ $(\delta_i)_{i\ge1}$ tends to zero. The point $x$ satisfies
$$
d(T^n(x),s(n))\le\delta_i,
$$
for each $i\ge1$ and $n\in A_i$. Also, for each $i\ge1$, we have 
$$
|A_i|=\lfloor(1-2^{-k_i})(a_{i+1}-a_i)\rfloor\ge (1-2^{-k_i}-\tfrac1{a_{i+1}-a_i})(a_{i+1}-a_i).
$$
Since $s$ is a quasi-orbit, the terms 
$$
\frac{|A_i|}{a_{i+1}-a_i}=1-2^{-k_i}-\frac1{a_{i+1}-a_i}
$$
tend to $1$, as required in the assertion of the lemma.
\end{proof}

Every specification $s:D\to X$ with a finite domain determines an \emph{empirical measure} on $X$,
$$
\mu_s=\frac1{|D|}\sum_{n\in D}\delta_{s(n)}.
$$
Thus, we can use a convex metric on the space $\M(X)$ of all measures on $X$ (compatible with the weak* topology) to measure the distance between specifications (represented by the associated empirical measures) and  measures.  

\begin{cor}\label{colo}\phantom{.}
\begin{enumerate}
    \item[(a)]
In the setup of Lemma~\ref{fulspec}, if we denote by $\rho_i$ the distance between (empirical measures associated with) the orbit segments $s|_{[a_i,a_{i+1})}$ and $s_x|_{[a_i,a_{i+1})}$ then 
$$
\lim_{i\to\infty}\rho_i=0.
$$
    \item[(b)]
If $y\in Y$, where $(Y,S)$ is another \tl\ \ds, then 
the distance between (empirical measure associated with) the joint specifications $(s,s_y)|_{[a_i,a_{i+1})}$ and $(s_x,s_y)|_{[a_i,a_{i+1})}$, also equals $\rho_i$ (in the maximum metric), hence these distances tend to zero as well.
\end{enumerate}
\end{cor}

The following facts are standard, and their proofs will be omitted. 

\begin{lem}\label{sfacts}\phantom{.}
\begin{enumerate}
\item Let $x\in X$ be generic for an ergodic measure $\mu$ and let $s_x:\N_0\to X$ be the orbit of $x$, that is $s_x(n)=T^n(x)$ ($n\ge0$). Fix a $\gamma>0$. Then, for sufficiently large $n$ and a large multiple $Nn$ of $n$, if we divide the orbit segment $s_x|_{[0,Nn)}$ into $N$ subsegments of length $n$, then the vast majority (at least $\lfloor(1-\gamma)N\rfloor$) of these subsegments will be $\gamma$-close to $\mu$.
\item Any finite specification such that all empirical measures associated with its orbit segments are $\gamma$-close to a single \im\ $\mu$, is $\gamma$-close to $\mu$.
\end{enumerate}
\end{lem}

\begin{defn}\label{sgen}
Let $\F=(F_m)_{m\ge1}$ be a F\o lner \sq\ in $\N_0$. We will say that a gapless specification $s:\N_0\to X$ is \emph{$\F$-generic} for a measure $\mu\in\M(X)$ if
$$
\lim_{m\to\infty}\frac1{|F_m|}\sum_{n\in F_m}\delta_{s(n)} = \mu
$$
in the weak* topology.
\end{defn}

\section{The main proof}

We are in a position to prove the main theorem of this paper.

\begin{proof}[Proof of Theorem~\ref{ntdw1}]
The first step of the proof is to replace the F\o lner \sq\ $\F=(F_m)_{m\ge1}$ with a more convenient equivalent one.

Let $\F'=(F_{k_n})_{n\ge1}$ be the subsequence of $\F$ along which $y$ is generic for $\nu$. Let $R_0=0$ and for each $n\ge1$ let
$$
R'_n=\max\{\max(F_m):m\le k_n\},
$$
and then we let $R_n$ be the smallest multiple of $n(n+1)$ greater than $R'_n$. Replacing, if necessary, $\F'$ by a subsequence, we may assume that for every $m\ge k_n$, $|F_m|$ is much larger than $R_{n-1}$. Thus, by making an insignificant modification of $\F$, we can arrange that for every $m\ge k_n$, we have $F_m\subset[R_{n-1},\infty)$. Consequently, for $m\in(k_n,k_{n+1}]$, we have $F_m\subset[R_{n-1},R_{n+1})$, while $F_{k_n}\subset[R_{n-1},R_n)$. In particular, the sets $F_{k_n}$ are pairwise disjoint.

By Lemma~\ref{foint}, we may assume that for every $m\ge k_n$, $F_m$ consists of intervals much longer than~$n$. By another insignificant modification of $\F$, we can arrange the following:
\begin{equation}
\begin{minipage}{0.9\linewidth}
for every $m\in[k_n,k_{n+1}]$, $F_m$ consists of intervals of the form $[c,d)$, where both $c$ and $d$ are divisible by $n(n+1)$.
\end{minipage}
\label{text}
\end{equation}

After these modifications to $\F$, we can apply the gap-removal technique that will allow us to use \cite[Theorem~1.3]{DW} verbatim (i.e., for the standard F\o lner \sq\ in $\N_0$), thereby avoiding the need to rewrite the entire proof from \cite{DW}.

Let $F=\bigcup_{n\ge1}F_{k_n}$ (recall that this is a disjoint union), and denote by $s_y^F:F\to Y$ the restriction of the orbit $s_y$ of $y$ to $F$. This specification consists of orbit segments over the intervals that constitute $F$. After removing the gaps (as described in Definition~\ref{specif}(6)), we obtain a gapless specification $\tilde s_y$ with the same (but repositioned) orbit segments as in $s^F_y$. Although $\tilde s_y$ is not an $S$-orbit in $Y$, it represents a single point in the larger system $(Y^{\N_0},\sigma)$, where $\sigma$ denotes the shift. The original system $(Y,S)$ can be viewed as the subsystem of $(Y^{\N_0},\sigma)$ consisting of $S$-orbits. In this sense, $\nu$ is an \im\ on $(Y^{\N_0},\sigma)$. It is elementary to see that the point $\tilde s_y$ is quasi-generic for $\nu$ with respect to the standard F\o lner \sq\ in $\N_0$. More precisely, $\tilde s_y$ is $\mathcal G$-generic for $\nu$, where $\mathcal G=([0,j_n))_{n\ge1}$ and $j_n=\sum_{n'\le n}|F_{k_{n'}}|$. This allows us to apply verbatim \cite[Theorem~1.3]{DW}, which asserts that there exists a point $\tilde x\in X$ that is generic for $\mu$ along the standard F\o lner \sq\ and such that the pair $(\tilde x,\tilde s_y)$ is a $\mathcal G'$-generic point for $\xi$ in $X\times Y^\N_0$, where $\mathcal G'=([0,j_{l_n}))_{n\ge1}$ is some subsequence of $\mathcal G$.

For subsequent construction, we need to replace the orbit $s_{\tilde x}$ of  $\tilde x$ by a certain gapless specification. By~\eqref{text}, for each $n\ge1$, the length of the interval $[j_n,j_{n+1})$ (which is equal to $|F_{k_n}|$) is a large multiple of $n$. We let $\gamma_n$ be the smallest (or nearly the smallest if the smallest does not exist) $\gamma$, for which both statements of Lemma~\ref{sfacts} hold for $n$, $\tilde s_x$ and $N=\frac{|F_{k_n}|}n$. Clearly, $\gamma_n\to 0$~in~$n$. 

We divide $s_{\tilde x}|_{[j_n,j_{n+1})}$ into subsegments of length $n$. By~Lemma~\ref{sfacts}(1), the ergodicity of $\mu$, and since $j_{n+1}$ is much larger than $j_n$, the vast majority (all but at most $\gamma_n$-fraction) of these subsegments are $\gamma_n$-close to $\mu$. We now replace each subsegment that is not $\gamma_n$-close to $\mu$ with one that is. We carry out this modification for all $n\ge1$. As a result, we obtain a new gapless specification in $X$, which we denote simply by $s$. Since $s$ differs from $s_{\tilde x}$ only on a set of density zero (with respect to the standard F\o lner \sq), $s$ is generic for $\mu$, and the joint specification $(s,s_{\tilde y})$ is $\mathcal G'$-generic for $\xi$ in $X\times Y$ (since we speak about generic specifications, rather than points, we no longer need to refer to $Y^{\N_0}$).

We now apply, to the joint specification $(s,s_{\tilde y})$, a procedure inverse to the gap-removal. Namely, we enumerate $F$ increasingly as $\{f_1,f_2,f_3,\dots\}$ and we define $\hat s:F\to X$ and $s':F\to Y$ by
$$
\hat s(f_i) = s(i), \ s'(f_i)=s_{\tilde y}(i), \ \ (i\ge0).
$$
Since we have reversed the procedure of gap removal, we obviously have $s'=s^F_y$ (the restriction of the orbit of $y$ to $F$), while $\hat s$ is some specification with the domain $F$, such that for each $n\ge1$ its orbit segments contained in $[R_{n-1},R_n)$ have their endpoints divisible by $n$.

It is clear that the (interesting for us) asymptotic properties of the joint specification $(\hat s,s')$ with respect to the F\o lner \sq \ $\F'$ are the same as those of $(s,s_{\tilde y})$ with respect to $\mathcal G$: $\hat s$ is $\F'$-generic for $\mu$, while $(\hat s,s^F_y)$ is $\F''$-generic for $\xi$, where $\F''=(F_{k_{l_n}})_{n\ge1}$ is a subsequence~of~$\F'$ (the indices $l_n$ are the same as in the definition of $\mathcal G'$).
 
Our next step is to extend the specification $\hat s$ to the gaps of $F$ creating a gapless specification. Fix an $n\ge1$ and note that all gaps of $F$ contained in the interval $[R_{n-1},R_n)$, and the intersections of the gaps containing $R_{n-1}$ and $R_n$ with this interval, have lengths divisible by $n$. We pick any orbit segment in $X$ of length $n$ which is $\gamma_n$-close to $\mu$ (as we know, such a segment exists) and we repeat it periodically within every gap of $F$ contained in $[R_{n-1},R_n)$ and within the intersections of the gaps containing $R_{n-1}$ and $R_n$ with this interval. We perform this procedure for every $n\ge1$. We denote the resulting gapless specification again by $\hat s$. Clearly, since $\hat s$ has been modified outside $F$, none of the asymptotic properties of $\hat s$ with respect to the F\o lner \sq\ $\F'$ (and its sub\sq s) have changed.

We note the following property of $\hat s$: 
\begin{equation}
\begin{minipage}{0.9\linewidth}
For each $n\ge1$, $\hat s|_{[R_{n-1},R_n)}$  splits into orbit segments of length $n$, all of which are $\gamma_n$-close to $\mu$.\end{minipage}
\label{mini}
\end{equation}
From now on we will view $\hat s$ as consisting of orbit segments arising from this natural splitting, which we will call \emph{basic segments}.  

We will show that $\hat s$ is $\F$-generic for $\mu$. Choose a large $m\ge1$ and let $n$ be a unique integer such that $m\in(k_n,k_{n+1}]$. Then $F_m\subset[R_{n-1},R_{n+1})$. By \eqref{text}, the endpoints of the intervals that make up $F_m$ are divisible by both $n$ and $n+1$.
By~\eqref{mini}, multiples of $n$ divide $\hat s|_{[R_{n-1},R_n)}$ into basic segments of lengths $n$ all of which are $\gamma_n$-close to $\mu$ and similarly, multiples of $n+1$ divide $\hat s|_{[R_n,R_{n+1})}$ into basic segments of lengths $n+1$ all of which are also $\gamma_{n+1}$-close to $\mu$. By Lemma~\ref{sfacts}(2), we find that $\hat s|_{F_m}$ is within $\max\{\gamma_n,\gamma_{n+1}\}$ distance of $\mu$ and therefore $\hat s$ is indeed $\F$-generic for $\mu$.  

The final step is the application of Lemma~\ref{fulspec} and replacing $\hat s$ by an orbit. By the lemma, there exists a point $x\in X$ whose orbit approximates $\hat s$ on every basic segment up to $\delta_i$ at each coordinate of a large subset of the domain of that segment. By Corollary~\ref{colo}, the distance between the empirical measure associated with the basic segment number $i$ of $\hat s$ and that associated with the corresponding segment of $s_x$ is some number $\rho_i$ which tends to zero as $i$ grows. The measures associated with analogous segments of $(\hat s,s_y)$ and $(s_x,s_y)$ are also $\rho_i$-close. Because, for large $m$, the restriction $(s_x,s_y)|_{F_m}$ is a concatenation of basic segments with large indices~$i$, it is obvious that $s_x$ (equivalently, $x$) is $\F$-generic for $\mu$ and $(x,y)$ is $\F''$-generic~for~$\xi$. This concludes the proof of the theorem.
\end{proof}

\end{document}